\documentclass[10pt]{article}
\usepackage[T1]{fontenc}
\usepackage{lmodern}
\usepackage{arxiv}
\usepackage{amsmath,amssymb,graphicx,booktabs}
\usepackage[font=small,labelfont=bf,labelsep=period,hypcap=false]{caption}
\usepackage[numbers]{natbib}
\usepackage[hidelinks,pdfencoding=auto]{hyperref}
\newcommand{\papertitle}{AISBridge: Vessel Trajectory Imputation Using Stochastic Bridges}
\hypersetup{
  pdftitle={\papertitle},
  pdfauthor={Maksym Zhenirovskyy, Ion Matei, Hon Yung Wong},
  pdfkeywords={AIS, trajectory imputation, vessel trajectory, mixture model, stochastic bridges},
  pdflang={en}
}

\newcommand{\Normal}{\mathcal N}
\title{\parbox{0.78\linewidth}{\centering\fontsize{16}{18}\selectfont\papertitle}}
\author{%
  \large Maksym Zhenirovskyy\textsuperscript{*}\qquad Ion Matei\qquad Hon Yung Wong\\[3pt]
  Fujitsu Research of America, 4655 Great America Pkwy, Santa Clara, 95124, CA, USA\\[2pt]
  \small\textsuperscript{*}Corresponding author\quad
  \href{mailto:mzhenirovskyy@fujitsu.com}{\nolinkurl{mzhenirovskyy@fujitsu.com}}%
}
\date{}
\renewcommand{\shorttitle}{AISBridge}
\renewcommand{\undertitle}{A Preprint\par\vspace{-16pt}}
\begin{document}
\vspace*{-3\baselineskip}
\maketitle
\enlargethispage{2\baselineskip}

\begin{abstract}
  \fontsize{9.5}{10}\selectfont
  AISBridge reconstructs missing positions in Automatic Identification System (AIS) records by combining historical vessel tracks with a stochastic free-motion model. Without neural network training or a GPU, AISBridge achieves accuracy comparable to state-of-the-art generative models. Endpoint positions and velocities determine the posterior probability of each historical passage and of free motion. AISBridge uses these probabilities to average positions at each missing time. Newly observed AIS tracks can inform later reconstructions without model retraining. We reconstructed 46,290 gaps in 15,430 test windows from cargo vessels and tankers in Danish waters. We compared our errors with published results for AISFlow, a conditional flow matching model with 17.36 million parameters trained for 200 epochs. For AISBridge, we estimated two free-motion parameters from the tracks of 300 vessels. Both methods reduced mean absolute coordinate error by about 85\% relative to linear interpolation on their respective test sets for gaps of six, eight, and ten hours. AISBridge achieved lower normalized mean absolute error at six and ten hours and lower normalized root mean square error at all three durations.
\end{abstract}

\section{Introduction}
To identify a ship in a satellite radar image, an analyst can compare the detection with vessel positions from the Automatic Identification System (AIS)~\cite{li2025}. The nearest AIS report may be minutes or hours from the time of the image~\cite{kroodsma2022}. The longer the interval, the more uncertain the ship's position becomes~\cite{graziano2019}.

Ships broadcast their position, speed, and course over ground by radio~\cite{imo2015}. Offshore, hours can pass between satellite overflights even when a ship transmits continuously~\cite{welch2022,greidanus2016}. Crews sometimes disable AIS to conceal activity~\cite{paolo2024}. Reconstructing positions between reports is called \emph{vessel trajectory imputation}.

Some applications need the entire track. A gap can hide a channel transit from a traffic count~\cite{trajdiff} or obscure which of two vessels crossed first~\cite{aisflow}. Estimates of port occupancy in Tokyo Bay depend on whether a vessel stayed moored or left and returned during a gap~\cite{hutten2026}. Mapping fishing activity during suspected AIS shutdowns likewise requires allocating the missing hours to plausible locations~\cite{welch2022}. Longer gaps admit more routes and speed changes between the same two reports~\cite{aisflow,hammond2012}.

Consider the four missing reports in Figure~\ref{fig:workflow}. An analyst needs the ship's position at the second missing time to check a radar detection. AISBridge estimates it from the two bounding AIS reports and a collection of past tracks.

First, we search past voyages for passages of similar duration that start and end near the reported positions. The \hyperlink{workflow-prior}{green panel} shows two examples, a northern route and a southern one. Free motion allows for routes absent from the archive.

Second, we adjust the pace of each passage to fit the gap and compare both endpoint positions and velocities with the reports. For free motion, we check how well the first report predicts the second. This evidence and the prior probabilities determine the weights in the \hyperlink{workflow-weights}{table on the right of Figure~\ref*{fig:workflow}}.

Third, we move the ends of each historical passage to the observed positions and adjust the path between them. We also correct the free-motion forecast using the AIS report after the gap. At each missing time we average the resulting positions with the same weights. The second purple diamond on the \hyperlink{workflow-paths}{bottom map} gives the position the analyst needs.

AISBridge searches past voyages each time it fills a gap. If ships begin using a new channel, we can add their observed tracks to the archive. The new route can then inform the next estimate without retraining a model (see Section~\ref{sec:cost}).

We show that AISBridge can match state-of-the-art accuracy without network training or a GPU. AISBridge and AISFlow reduced mean absolute error by about 85\% relative to linear interpolation on their respective test sets, compared with 72 to 74\% for TrajDiff~\cite{trajdiff,aisflow}. AISBridge achieved the largest reduction at six and ten hours.

\begingroup
\captionsetup{hypcap=true}
\begin{figure}[p]
  \centering
  \newsavebox{\workflowchart}
  \sbox{\workflowchart}{\includegraphics[width=\linewidth,height=0.91\textheight,keepaspectratio]{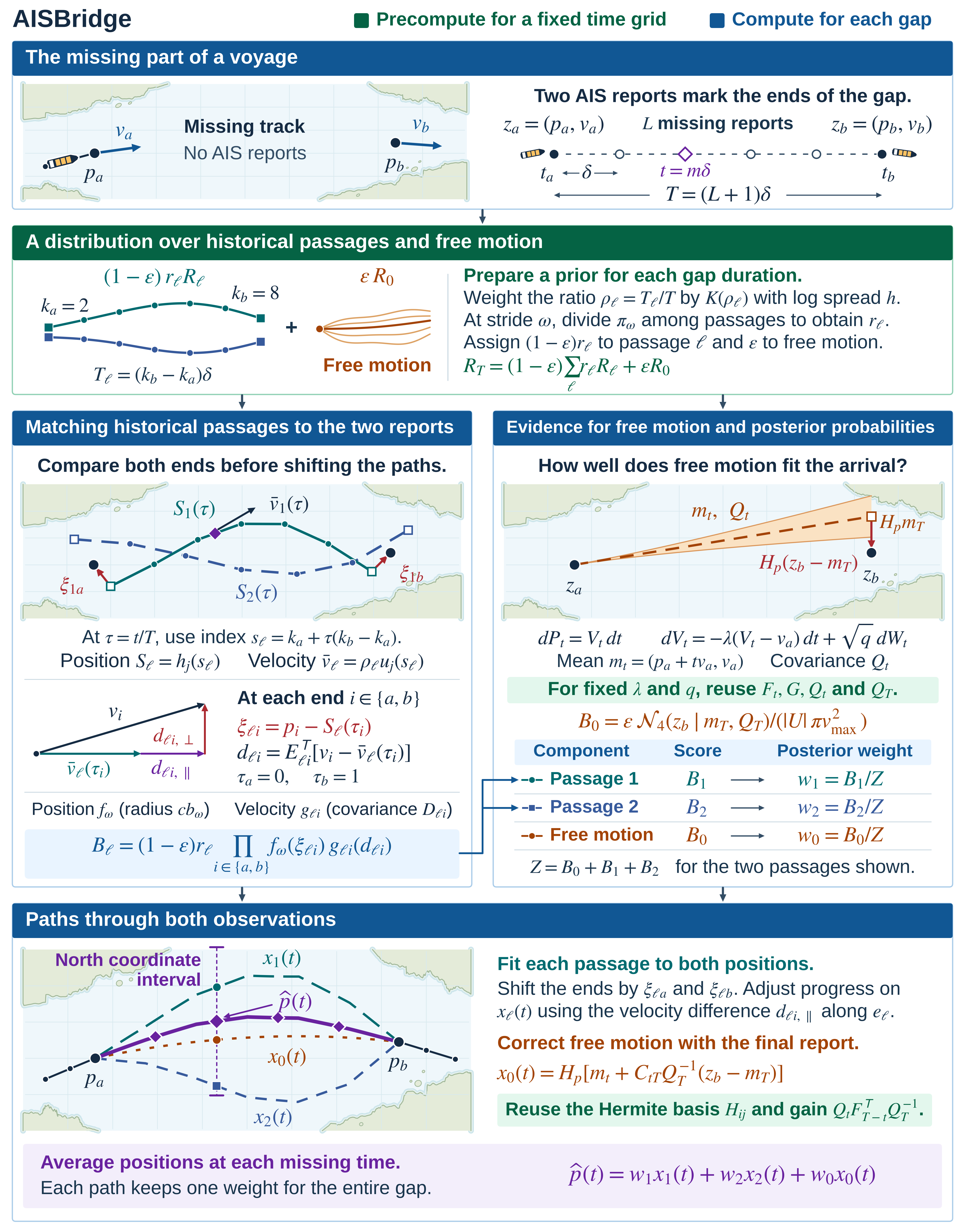}}
  \newcommand{\charttarget}[3]{\makebox[0pt][l]{\hspace{#2\wd\workflowchart}\raisebox{#3\ht\workflowchart}[0pt][0pt]{\hypertarget{workflow-#1}{}}}}
  \charttarget{gap}{0}{.97}%
  \charttarget{prior}{0}{.82}%
  \charttarget{history}{0}{.67}%
  \charttarget{motion}{.50}{.67}%
  \charttarget{weights}{.50}{.41}%
  \charttarget{paths}{0}{.27}%
  \usebox{\workflowchart}
  \caption{AISBridge reconstructs four missing positions between AIS reports $z_a$ and $z_b$. Green marks calculations shared across gaps on the same time grid. Blue marks those repeated for each gap. The prior~\eqref{eq:reference} combines two example passages with free motion. Equations~\eqref{eq:register} to~\eqref{eq:histweight} score the passages. Equations~\eqref{eq:ou} and~\eqref{eq:freeweight} score free motion. The table divides each score $B_k$ by the total $Z$ to obtain $w_k$ in~\eqref{eq:posterior}. Equations~\eqref{eq:histpath} to~\eqref{eq:mean} give the paths and their weighted mean $\widehat p(t)$. The bar marks the north coordinate interval~\eqref{eq:interval} at the second missing time.}
  \label{fig:workflow}
\end{figure}
\endgroup
\clearpage

\section{Related work}\label{sec:related}
\subsection{Vessel trajectory imputation}
\paragraph{Interpolation and stochastic motion.}
Linear interpolation assumes that the vessel maintains a constant velocity across the gap. Kinematic interpolation estimates acceleration from nearby reports~\cite{kinematic}. Either method can miss a detour if the vessel returns to its original course before the next report.

One probabilistic approach generates possible tracks by sampling an intermediate time and position, then repeating the procedure on either side. For sufficiently short intervals it follows the shortest route at constant speed~\cite{pathspace,hammond2012}. These simulated tracks helped locate missed transmissions in a study of AIS coverage~\cite{hammond2012}. AISBridge draws its candidate routes from observed voyages and computes the mean and covariance of its free-motion bridge analytically~\cite{linearbridge}.

\paragraph{Historical AIS tracks.}
Historical traffic can reveal where vessels turn between reports. DAISTIN searches a graph of representative AIS positions~\cite{daistin}. HABIT weights connections between spatial cells by observed transition counts~\cite{habit}. An extension of DAISTIN uses local directions of travel to find the most probable route within a distance limit~\cite{zaou2026}. Such graphs can join legs traveled by different ships. Each historical candidate in AISBridge preserves the sequence of maneuvers from one voyage.

Other methods use past tracks directly. AISClean matches trajectories by dynamic time warping~\cite{aisclean}. Low-rank tensor completion exploits patterns that recur across voyages~\cite{lowrank}. A hybrid method turns to historical passages as gaps lengthen~\cite{historical}. In AISBridge, even gaps of equal length can give history very different weights because each passage must explain both reports.

\paragraph{Generative models.}
TrajDiff uses conditional diffusion to fill a gap, repeatedly combining the imputed segment with the observed track during denoising~\cite{trajdiff}. For point prediction, AISFlow starts from a cubic Hermite curve through the observed positions and refines it with a learned flow conditioned on the surrounding track~\cite{aisflow}. AISBridge uses the Hermite basis to adjust a recorded passage. The passage supplies the intervening maneuvers, so we need only the two bounding reports from the target vessel.

\paragraph{Uncertainty in the reconstructed positions.}
AISFlow estimates the spread of predictions from 16 perturbed initial curves~\cite{aisflow}. AISBridge combines the variance of free motion with disagreement among the candidate paths. Both methods calibrate coordinate intervals using prediction errors on held-out data~\cite{aisflow,calibration}.

Historical displacements also help analysts locate vessels at the time of a radar image~\cite{kroodsma2022}. With two images in one gap, an analyst can follow each AISBridge passage consistent with the first detection to its predicted position in the second image.

\subsection{Bayesian filtering and trajectory smoothing}\label{sec:smoothing}
A filter estimates the state at a given time from observations up to that time. A fixed-interval smoother also uses later observations~\cite{sarkka2023}. For a missing AIS position, the report after the gap corrects the forecast from the report before it. The free-motion component of AISBridge treats both endpoint positions and velocities as exact. Under these conditions, the Rauch--Tung--Striebel (RTS) smoother applied to the same linear Gaussian dynamics yields exactly the free-motion mean and covariance. Continuous-time Gaussian process interpolation provides an equivalent way to evaluate both quantities between reports~\cite{barfoot2014}.

The analog ensemble Kalman smoother forecasts each step from similar archived states and their successors, then propagates information from later observations backward~\cite{lguensat2017}. Multiple-model smoothers can infer when the motion switches between regimes, such as a straight run and a turn~\cite{li2021}. AISBridge assigns one posterior weight to each complete historical passage. The same weight applies before, during, and after a turn.

Bayesian intent prediction combines stochastic bridges to possible destinations and arrival times, weighting each hypothesis by its prior probability and the likelihood of the observed track~\cite{ahmad2018}. A maritime application uses a graph built from historical AIS tracks to set mean velocities for piecewise Ornstein--Uhlenbeck motion along shipping lanes. An equilibrium-reverting velocity bridge then guides the forecast toward each candidate destination~\cite{tengesdal2022}. AISBridge observes the vessel's location and time at both ends of the gap. Its posterior weights describe the uncertainty about the route between those locations and the timing of maneuvers along it.

\section{AISBridge}\label{sec:method}
\begingroup
\setlength{\abovedisplayskip}{6pt plus 2pt minus 2pt}
\setlength{\belowdisplayskip}{6pt plus 2pt minus 2pt}
Figure~\ref{fig:workflow} illustrates one gap. Figure~\ref{fig:reconstruction} gives the calculation for any number of passages. We first adjust each passage to the gap duration. We then measure the endpoint offsets and use them to weight the passages before shifting the paths. After alignment every position offset would be zero.

\par\addvspace{10pt}
\noindent\begin{minipage}{\linewidth}
  \centering
  \includegraphics[width=0.97\linewidth]{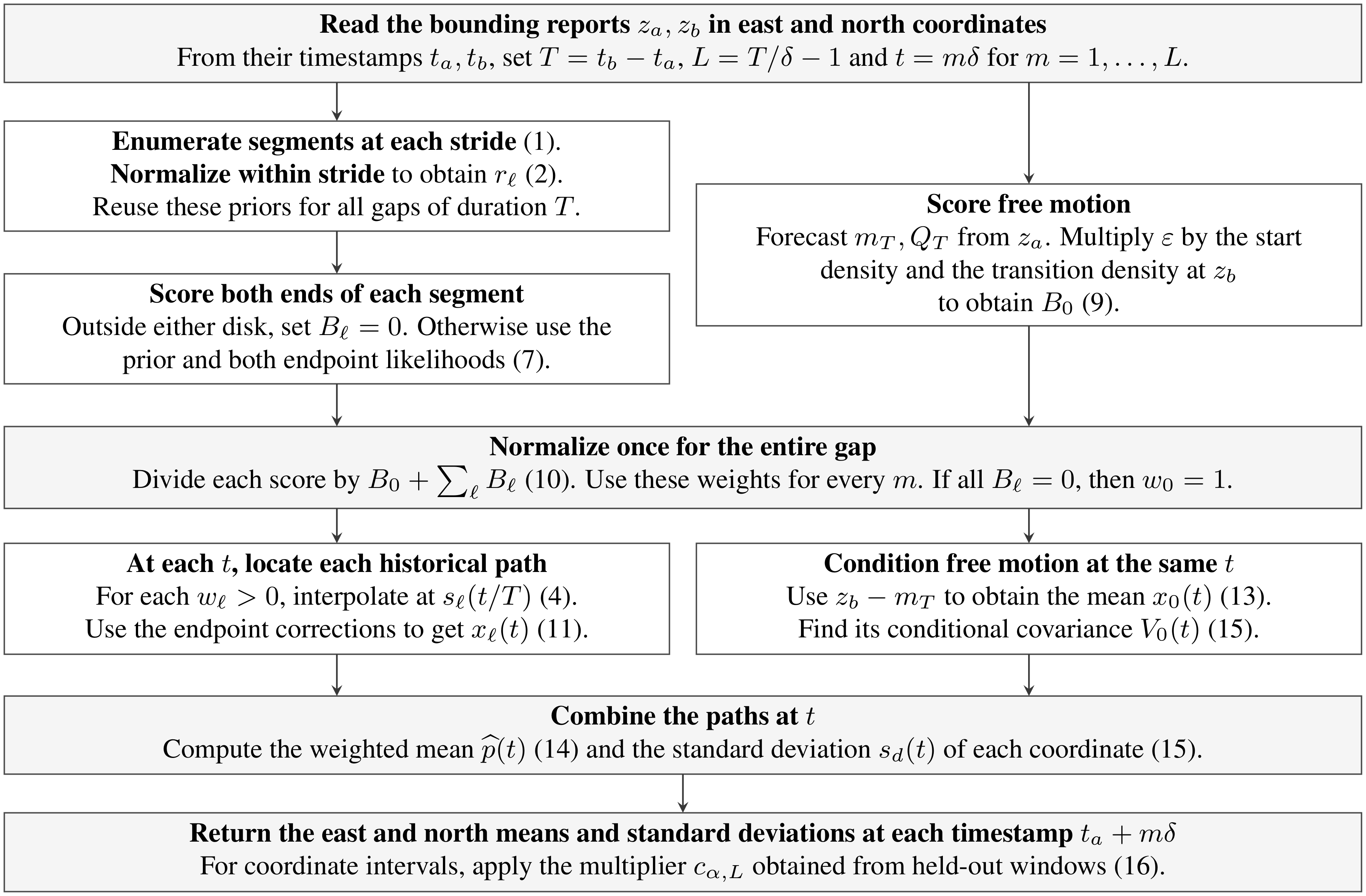}
  \captionof{figure}{Reconstructing one gap. The left branch scores historical passages. The right branch scores the forecast of the second AIS report from the first. We normalize the scores once, then use the same weights at each missing time to combine adjusted historical positions with the free-motion bridge mean. Numbers in parentheses refer to equations.}
  \label{fig:reconstruction}
\end{minipage}

\subsection{The missing part of a voyage}
We need the last AIS report before the gap, $z_a=(p_a,v_a)$ at time $t_a$, and the first report after it, $z_b=(p_b,v_b)$ at $t_b$. For $i\in\{a,b\}$, $p_i$ gives position in meters and $v_i$ gives velocity in m/s, both in east and north coordinates. The arrows on the \hyperlink{workflow-gap}{top map} show velocities derived from speed and course over ground.

On a grid with spacing $\delta$, let $L$ be the number of missing reports. We estimate positions at elapsed times $t=m\delta$ after $t_a$ for $m=1,\ldots,L$. The next observed report comes one step after the last missing one. Thus the gap length in the benchmark is $L\delta$, while the time between observations is $T=t_b-t_a=(L+1)\delta$.

In Figure~\ref{fig:workflow}, the reports at $0$ and $5\delta$ bracket four missing positions at $\delta,2\delta,3\delta,4\delta$. The hollow diamond marks $t=2\delta$, two fifths of the way through the interval. We can estimate the position at that time from AIS alone.

\subsection{A distribution over historical passages and free motion}
Historical passages of comparable duration suggest where the ship might turn or slow down. We also allow for routes absent from the archive by including a model of free motion.

We resample the archive at interval $\delta$ and join adjacent windows of each uninterrupted voyage. Track $j$ has $n_j$ samples indexed from zero. We search at several scales. A positive integer stride $\omega$ sets the spacing $\omega\delta$ between eligible endpoints. Larger strides let us search a wider area with fewer endpoints (Section~\ref{sec:matching}). We keep every intermediate sample.

A passage $\ell=(j,\omega,k_a,k_b)$ runs from sample $k_a$ to $k_b$ on track $j$ and lasts $T_\ell=(k_b-k_a)\delta$. Fitting it into $T$ multiplies its speed by $\rho_\ell=T_\ell/T$. We limit this relative change of pace in either direction by a factor $r_{\max}\geq1$. The candidate set is
\begin{equation}
  \mathcal A_\omega(T)=\left\{\ell:\quad 0\le k_a<k_b<n_j,\quad
  k_a,k_b\in\{0,\omega,2\omega,\ldots\},\quad r_{\max}^{-1}\le\rho_\ell\le r_{\max}\right\}.
  \label{eq:candidates}
\end{equation}
The squares in the \hyperlink{workflow-prior}{green panel} mark samples 2 and 8. Both qualify at stride 2. We fit their six intervals into five by multiplying speed by $6/5$. Overlapping passages count separately.

We assign each stride a share $\pi_\omega$ of the archive probability, with $\sum_\omega\pi_\omega=1$, to control the influence of fine strides that supply more pairs. Within a stride we weight passages using a lognormal density $K$ up to a constant, with mean zero and standard deviation $h$ on the log scale. Given that we use the archive, the probability $r_\ell$ of passage $\ell$ is
\begin{equation}
  K(\rho)=\frac{1}{\rho}\exp\!\left[-\frac{(\log\rho)^2}{2h^2}\right],
  \qquad
  r_\ell=\pi_\omega\frac{K(\rho_\ell)}
  {\displaystyle\sum_{k\in\mathcal A_\omega(T)}K(\rho_k)} .
  \label{eq:prior}
\end{equation}
The fraction in~\eqref{eq:prior} is the conditional probability at a given stride. Including the stride probability gives $\sum_{\ell\in\mathcal A_\omega(T)}r_\ell=\pi_\omega$. The same endpoints can qualify at several strides. The denominator includes distant passages so a single nearby match does not automatically receive its stride's entire share.

We choose one component for the whole gap, either a specific passage $\ell$ or free motion. A single choice preserves the sequence of maneuvers recorded on each passage.

Let $R_\ell$ be the joint law of the position path and both bounding AIS reports under passage $\ell$. Random offsets from the archived endpoint positions and velocities generate the two reports and determine the path corrections. Under the free-motion law $R_0$, an initial report and random changes in velocity generate the path and the second report.

With prior probability $\varepsilon$ for free motion and $(1-\varepsilon)r_\ell$ for each passage, the joint law of the path and reports is
\begin{equation}
  R_T=(1-\varepsilon)\sum_\ell r_\ell R_\ell+\varepsilon R_0 .
  \label{eq:reference}
\end{equation}
We reuse these priors for all gaps of the same duration on a fixed grid. A small positive $\varepsilon$ favors the archive while allowing free motion to take over when no passage matches.

\subsection{Matching historical passages to the two reports}\label{sec:matching}
Two ships can pass the same buoy in opposite directions. Their velocities distinguish the two passages even when the positions agree. We compare speeds after adjusting each passage to duration $T$.

To preserve the relative timing of turns, we read each passage at fraction $\tau=t/T$ of its duration. On track $j$ we linearly interpolate position $h_j(s)$ and reported velocity $u_j(s)$ at sample index $s$. This gives the index $s_\ell$, position $S_\ell$ and rescaled velocity $\bar v_\ell$ at the required time,
\begin{equation}
  s_\ell(\tau)=k_a+\tau(k_b-k_a),\qquad
  S_\ell(\tau)=h_j\big(s_\ell(\tau)\big),\qquad
  \bar v_\ell(\tau)=\rho_\ell u_j\big(s_\ell(\tau)\big).
  \label{eq:register}
\end{equation}
The purple diamond on the \hyperlink{workflow-history}{middle left map} marks index $2+(2/5)(8-2)=4.4$, between samples 4 and 5. Each second of the gap spans $6/5$ seconds of this passage, so we multiply the interpolated velocity by $6/5$.

The red arrows show position offsets $\xi_{\ell i}$ at ends $i\in\{a,b\}$, with $\tau_a=0$ and $\tau_b=1$. We resolve the velocity difference $d_{\ell i}$ along and across the historical course. The columns of $E_{\ell i}$ are the corresponding unit vectors, or east and north at rest. Thus
\begin{equation}
  \xi_{\ell i}=p_i-S_\ell(\tau_i),\qquad
  d_{\ell i}=\binom{d_{\ell i,\parallel}}{d_{\ell i,\perp}}
  =E_{\ell i}^{\mathsf T}\big[v_i-\bar v_\ell(\tau_i)\big].
  \label{eq:residuals}
\end{equation}
In the inset the purple arrow points along the course and the red arrow across it. Both affect the score.

To compare meters with m/s, we scale each discrepancy by its spread. The position density $f_\omega$ uses scale $b_\omega=\omega\sigma_p$ and cutoff radius $cb_\omega$. In the velocity density $g_{\ell i}$, the standard deviations start at $\sigma_v$ at rest and grow with speed. With $I$ the two-dimensional identity, set $D_{\ell i}=\sigma_v^2 I+\|\bar v_\ell(\tau_i)\|^2\operatorname{diag}(\gamma_\parallel^2,\gamma_\perp^2)$. The densities are
\begin{equation}
  f_\omega(\xi)=
  \frac{\mathbf1_{\{\|\xi\|\le cb_\omega\}}\exp[-\|\xi\|^2/(2b_\omega^2)]}
  {2\pi b_\omega^2(1-e^{-c^2/2})},\qquad
  g_{\ell i}(d)=\frac{\exp[-d^{\mathsf T}D_{\ell i}^{-1}d/2]}
  {2\pi\sqrt{\det D_{\ell i}}}.
  \label{eq:density}
\end{equation}
The residuals measure differences between voyages. We use Gaussian densities because their log likelihood penalizes squared deviations in units of each variable's spread. The position cutoff excludes endpoints beyond the search radius.

Given $\ell$ and $T$, we model $\xi_{\ell a},d_{\ell a},\xi_{\ell b},d_{\ell b}$ as independent. This approximation lets us score passages without estimating cross-covariances between offsets. Even under this assumption, the choice of passage links the positions and velocities at both ends. Multiplying the four densities by the prior gives
\begin{equation}
  B_\ell=\underbrace{(1-\varepsilon)r_\ell}_{\text{segment prior}}\,
  \underbrace{f_\omega(\xi_{\ell a})g_{\ell a}(d_{\ell a})}_{\text{first report}}\,
  \underbrace{f_\omega(\xi_{\ell b})g_{\ell b}(d_{\ell b})}_{\text{last report}}.
  \label{eq:histweight}
\end{equation}
The blue arrows in Figure~\ref{fig:workflow} carry the scores $B_1$ and $B_2$ from the \hyperlink{workflow-history}{historical passages} to the \hyperlink{workflow-weights}{probability table}. Either endpoint falling outside its matching disk makes the score zero.

\subsection{Evidence for free motion and posterior probabilities}
If only one passage matches, normalizing over the archive alone gives it probability one however poor the fit. Free motion provides a competing explanation of the two reports.

The \hyperlink{workflow-motion}{orange fan on the right} shows how the forecast spreads. Let $P_t$ and $V_t$ be the random position and velocity at time $t$, starting at $P_0=p_a$ and $V_0=v_a$. A two-dimensional standard Brownian motion $W_t$ drives velocity changes with acceleration noise intensity $q$. Velocity reverts toward $v_a$ at rate $\lambda>0$. The dynamics and mean state $m_t$ given $z_a$ are
\begin{equation}
  dP_t=V_t\,dt,\qquad dV_t=-\lambda(V_t-v_a)\,dt+\sqrt q\,dW_t,
  \qquad m_t=\binom{p_a+tv_a}{v_a}.
  \label{eq:ou}
\end{equation}
The dashed line follows $p_a+tv_a$. Over $s$ seconds a velocity deviation from $v_a$ decays in expectation by $e^{-\lambda s}$. We fit one pair $(\lambda,q)$ for all gaps (Section~\ref{sec:settings}). The second report supplies $v_b$. Let $Q_t$ be the $4\times4$ covariance of position and velocity at $t$ given $z_a$.

The orange square marks the predicted arrival $H_p m_T$, where $H_p=(I\;0)$ selects position. The red arrow shows the position part of the forecast error $z_b-m_T$. The Gaussian density $\Normal_4(z_b\mid m_T,Q_T)$ also accounts for the velocity error and its correlation with the position error.

To compare with~\eqref{eq:histweight}, we multiply this conditional density by the density of $z_a$. We take the initial position and velocity to be independent and uniform over a region $U$ of area $|U|$ and a disk of radius $v_{\max}$, respectively. Within this domain the score is
\begin{equation}
  B_0=\underbrace{\varepsilon}_{\text{free-motion prior}}\,
  \underbrace{\frac{1}{|U|\pi v_{\max}^2}}_{\text{first report}}\,
  \underbrace{\Normal_4(z_b\mid m_T,Q_T)}_{\text{last report given the first}} .
  \label{eq:freeweight}
\end{equation}
The total score $Z$ is the joint density of the two reports under~\eqref{eq:reference}. By Bayes' rule the posterior weights are
\begin{equation}
  Z=B_0+\sum_\ell B_\ell,\qquad
  w_0=\frac{B_0}{Z},\qquad w_\ell=\frac{B_\ell}{Z}.
  \label{eq:posterior}
\end{equation}
The \hyperlink{workflow-weights}{probability table} in Figure~\ref{fig:workflow} illustrates $Z=B_0+B_1+B_2$ for two passages. In general, we sum over all candidates and use the same weights throughout the gap. If all historical scores vanish and $B_0>0$, then $w_0=1$.

\subsection{Paths through both observations}
The weights tell us how much each candidate contributes. To estimate the position at any missing time $t$, we fit each historical path to $p_a,p_b$ and use $z_b$ to correct the free-motion forecast from $z_a$.

\paragraph{Historical passages.}
Compare the teal path on the \hyperlink{workflow-history}{middle left map} and the \hyperlink{workflow-paths}{bottom map}. The red arrows point in different directions, so a single translation cannot align both ends. We blend the shifts with cubic Hermite functions $H_{01}=3\tau^2-2\tau^3$ and $H_{00}=1-H_{01}$ so that the nearer endpoint has more influence.

Higher speed at departure can bring the ship to the bend earlier. We adjust progress along the unit vector $e_\ell(\tau)$ of $\bar v_\ell(\tau)$, setting $e_\ell=0$ at rest. With $H_{10}=\tau(1-\tau)^2$ and $H_{11}=-\tau^2(1-\tau)$, the position is
\begin{equation}
  x_\ell(t)=S_\ell(\tau)
  +\underbrace{H_{00}\xi_{\ell a}+H_{01}\xi_{\ell b}}_{\text{fit the two positions}}
  +\underbrace{T\big(H_{10}d_{\ell a,\parallel}+H_{11}d_{\ell b,\parallel}\big)e_\ell(\tau)}_{\text{adjust progress along the route}} .
  \label{eq:histpath}
\end{equation}
Multiplying the along-course residuals (purple in the \hyperlink{workflow-history}{velocity diagram}) by $T$ gives displacements. Both $H_{10}$ and $H_{11}$ vanish at the ends, so the correction preserves both positions. Across-course residuals affect only the score. Reported velocities need not equal derivatives of the adjusted path.

\paragraph{Free motion.}
The second report places the ship south of the orange square in the \hyperlink{workflow-motion}{middle right panel}. A turn before $t$ can affect both that report and the missing position at $t$. A later turn can affect only the report. We use the covariance of the two forecast errors to correct the earlier estimate.

The matrix $F_t$ propagates state deviations. Its right blocks give the velocity decay and the resulting displacement. The matrix $G$ maps noise into velocity. Integrating the contributions of independent increments gives
\begin{equation}
  F_t=\begin{pmatrix}I & \dfrac{1-e^{-\lambda t}}{\lambda}I\\[2pt]0&e^{-\lambda t}I\end{pmatrix},
  \qquad G=\binom{0}{I},\qquad
  Q_t=q\int_0^t F_sGG^{\mathsf T}F_s^{\mathsf T}\,ds .
  \label{eq:transition}
\end{equation}
The forecast errors at $t$ and $T$ share the noise up to $t$, so their cross-covariance is $C_{tT}=Q_tF_{T-t}^{\mathsf T}$. Conditioning~\eqref{eq:ou} on both reports gives a Gaussian bridge~\cite{linearbridge} with mean position
\begin{equation}
  x_0(t)=H_p\big[m_t+C_{tT}Q_T^{-1}(z_b-m_T)\big].
  \label{eq:freepath}
\end{equation}
The gain $C_{tT}Q_T^{-1}$ transfers the final state error to time $t$. It starts at zero and reaches the identity at $T$, so the orange curve on the \hyperlink{workflow-paths}{bottom map} meets both endpoints. A fixed time grid and model let us reuse the gain and Hermite functions.

The filtered state at $t$ has mean $m_t$ and covariance $Q_t$. The exact report $z_b$ fixes the state at $T$ with zero covariance. One RTS backward step therefore gives the same gain~\cite[Theorem~12.5]{sarkka2023}, the position mean~\eqref{eq:freepath} and a reduction of $C_{tT}Q_T^{-1}C_{tT}^{\mathsf T}$ in the state covariance.

\paragraph{The conditional path distribution.}
The paths on the \hyperlink{workflow-paths}{bottom map} meet both observations and diverge inside the gap. The posterior mean minimizes expected squared position error at each $t$.

Conditioning~\eqref{eq:reference} on both reports gives a \emph{pinned bridge}~\cite{leonard}. Each passage yields one path~\eqref{eq:histpath}, represented by the point mass $\delta_{x_\ell}$. The orange curve shows the mean of the many paths allowed by the free-motion bridge $\mathcal P_0^{ab}$. With the weights in~\eqref{eq:posterior}, the path distribution $\mathcal P^{ab}$ and its mean $\widehat p(t)$ are
\begin{equation}
  \mathcal P^{ab}=w_0\mathcal P_0^{ab}+\sum_\ell w_\ell\delta_{x_\ell},
  \qquad
  \widehat p(t)=w_0x_0(t)+\sum_\ell w_\ell x_\ell(t).
  \label{eq:mean}
\end{equation}
At $t=2\delta$, the teal circle and blue square mark the two adjusted passages in Figure~\ref{fig:workflow}. The orange circle marks the free-motion mean. Their weighted average gives the second purple diamond.

\subsection{Computation and uncertainty}
We search for archived endpoints within $c b_\omega$ of $p_a$ and $p_b$ at each stride, retaining pairs that satisfy~\eqref{eq:candidates}. This search skips passages with zero likelihood and leaves the denominator in~\eqref{eq:prior} unchanged. We compute weights in log space, discard at most $10^{-6}$ of the posterior archive mass and rescale the retained archive weights to sum to $1-w_0$.

The free-motion bridge has its own spread, and the candidate positions can disagree. Figure~\ref{fig:workflow} illustrates the latter with two passages and one free-motion mean. Let $V_0(t)$ be the bridge position covariance after the RTS update. For coordinate $d$ (east or north), write $x_{k,d}(t)$ for the mean of component $k$, including free motion at $k=0$. Then
\begin{equation}
  \begin{aligned}
    V_0(t)   & =H_p\big[Q_t-C_{tT}Q_T^{-1}C_{tT}^{\mathsf T}\big]H_p^{\mathsf T}, \\
    s_d^2(t) & =w_0[V_0(t)]_{dd}
    +\sum_k w_k\big[x_{k,d}(t)-\widehat p_d(t)\big]^2 .
  \end{aligned}
  \label{eq:spread}
\end{equation}
Only free motion contributes variance within a component. For the north coordinate, the sum weights the squared vertical distance of each colored marker from the purple diamond by the corresponding probability.

Even closely agreeing paths can miss the vessel. For each gap length, we pool $n$ validation coordinates $y_d(t)$ over both axes and all missing times. We rank the errors $|y_d(t)-\widehat p_d(t)|/(s_d(t)+\eta)$, where $\eta=200$~m allows for error at zero spread. For target coverage $\alpha$, let $c_{\alpha,L}$ be the score at rank $\min\{n,\lceil(n+1)\alpha\rceil\}$ in ascending order~\cite{calibration,aisflow}. The \hyperlink{workflow-paths}{purple bracket} shows the north coordinate interval at $t=2\delta$. For one coordinate at any missing time the interval is
\begin{equation}
  \widehat p_d(t)\ \pm\ c_{\alpha,L}\,[s_d(t)+\eta] .
  \label{eq:interval}
\end{equation}

\endgroup

\section{Evaluation on Danish AIS records}\label{sec:eval}
\subsection{Voyages and missing observations}
We used public Danish Maritime Authority records~\cite{dma} for Class~A cargo vessels and tankers in the AISFlow region ($53.5$ to $59.0^\circ$N, $7.5$ to $14.0^\circ$E) from July 2022 through March 2023~\cite{aisflow}. We lacked the authors' code, processed windows, and test masks. We therefore built our own windows and used the published errors for AISFlow and TrajDiff~\cite{aisflow,trajdiff}.

We kept the first report per vessel per minute, excluded moored and anchored vessels, and retained speeds from 0.5 to below 30 knots. We split tracks at silences over two hours and jumps implying speeds above 30 knots, using a minimum elapsed time of one minute. We required 20 reports spanning at least four hours. We interpolated position and speed linearly every five minutes and course via its unit vector. We used an azimuthal equidistant projection centered at $56.25^\circ$N, $10.75^\circ$E and resolved velocities into east- and north-components.

We randomly split 77,149 non-overlapping windows of 144 samples into archive (54,004), validation (7,715), and test (15,430) sets. Joining consecutive archive windows from the same voyage gave 41,230 tracks. Appendix~\ref{app:archive} examines alternative splits. In each validation and test window, we separately masked 72, 96, and 120 consecutive positions (6, 8, and 10~h). For each length, we drew the start position uniformly, leaving at least one sample on each side.

\subsection{Two comparisons and their error measures}
\paragraph{Identical gaps.}
We compared AISBridge with free motion alone ($\varepsilon=1$) and linear interpolation between the two observed positions. For each gap length, we averaged the distances between estimated and withheld positions~\cite[Eqs.~(22) and~(24)]{kang2026}. We approximated each distance to first order on a sphere~\cite[Eqs.~(6.63) and~(6.73)]{torge2012}, using the latitude of each withheld position as the reference latitude. Let $\varphi$ and $\psi$ denote the withheld latitude and longitude in degrees, and let hats denote estimates. For method $M$, the mean distance error (MDE) in kilometers is
\begin{equation}
  \mathrm{MDE}_M=111.195\,\left\langle\sqrt{(\widehat\varphi-\varphi)^2+
    [(\widehat\psi-\psi)\cos\varphi]^2}\,\right\rangle.
  \label{eq:distance}
\end{equation}
For an Earth radius of $R_\oplus=6371$~km, one degree of latitude spans $\pi R_\oplus/180\approx111.195$~km. At latitude $\varphi$, one degree of longitude spans $\cos\varphi$ times that distance. We used the same conversion in meters for the coordinate errors in~\eqref{eq:interval}.

\paragraph{Published benchmarks.}
AISFlow~\cite[Table~1]{aisflow} and TrajDiff~\cite[Table~3]{trajdiff} report mean absolute error (MAE) and root mean square error (RMSE) separately for latitude and longitude in degrees. Linear interpolation (LI) provides a common measure of gap difficulty. For each error measure $E$ and each duration, we average the two coordinate errors and divide by the corresponding LI average in the same study.
\begin{equation}
  \overline E_M=\frac{E_{M,\mathrm{lat}}+E_{M,\mathrm{lon}}}{2},
  \qquad R_E=\frac{\overline E_M}{\overline E_{\mathrm{LI}}}.
  \label{eq:normalized}
\end{equation}
A ratio $R_E$ of 0.15 means that the method removed 85\% of the interpolation error. Normalization corrects for differences in difficulty that scale both errors proportionally.

\paragraph{Sampling uncertainty.}
We resampled the 4,640 test vessels with replacement 2,000 times, keeping all windows for each sampled vessel, identical masks across methods and a fixed archive. The 2.5th and 97.5th percentiles quantify variation across our test vessels.

\subsection{Model settings and validation}\label{sec:settings}
Strides of 1, 2, and 4 samples received probabilities of 0.60, 0.25, and 0.15. With $\sigma_p=1$~km and $c=4$, their search radii were 4, 8, and 16~km. We set $r_{\max}=2$ and $h=0.20$ for duration, and $\sigma_v=0.25$~m/s, $\gamma_\parallel=0.05$ and $\gamma_\perp=0.12$ for velocity. We assigned free motion a small prior probability $\varepsilon=0.01$. Its initial state density used $|U|=2.455\times10^{11}$~m$^2$ and $v_{\max}=15.43$~m/s (about 30 knots).

We estimated $\lambda$ and $q$ jointly from 300 cargo vessels and tankers observed on 28 March 2026, outside the evaluation period. At horizons of 15, 30, 60, 120, 240, and 480 minutes, we compared the east and north errors of $p_a+tv_a$ with the position variance in~\eqref{eq:transition}. Maximizing the sum of marginal Gaussian log likelihoods gave $\lambda=2.89\times10^{-5}$~s$^{-1}$ and $q=1.08\times10^{-3}$~m$^2$\,s$^{-3}$.

We compared 26 configurations on 3,000 validation windows, averaging MDE at 6 and 10~h. Changing $\varepsilon$ from 0.01 to 0.0001 or 0.5 changed MDE from 2.032~km to 2.030 or 2.045~km, respectively. Keeping only the finest scale (stride 1, spread 1~km, radius 4~km) increased MDE by 2.1\%. Keeping adjacent archive windows separate had the same effect. Section~\ref{sec:cost} isolates the effect of stride at fixed spatial scales. Removing the correction for progress along the route in~\eqref{eq:histpath} increased error by 6.6\%. The best configuration reduced error by only 0.4\%, to 2.024~km, so we retained the stated settings. We used all 7,715 validation windows to calibrate the intervals in~\eqref{eq:interval}.

\section{Results}\label{sec:results}
AISBridge reconstructed all 46,290 gaps on CPUs without neural network training or a GPU. We indexed the archive, estimated two motion parameters, and calibrated the prediction intervals on validation data. AISFlow reports 200 training epochs for a network with 17.36 million parameters~\cite[Tables~5 and~6]{aisflow}.

On the test set, reconstruction averaged 113~ms of elapsed worker time per gap. We summed the times spent computing positions and variances in batches of up to 100 gaps across CPU workers and divided by 46,290. This includes building the search trees on first use and excludes data loading, evaluation, and interval calibration. The different hardware and timing procedures preclude a direct speed comparison with AISFlow~\cite[Table~2]{aisflow}.

\subsection{Accuracy relative to published models}
AISBridge had lower coordinate errors than the published AISFlow and TrajDiff results at all three durations (Table~\ref{tab:benchmark}). Its mean coordinate MAE was 6 to 8\% lower than AISFlow's (Figure~\ref{fig:errorbars}).

\addvspace{8pt}
\noindent\begin{minipage}{\linewidth}
\centering
\captionof{table}{Coordinate mean absolute error (MAE) and root mean square error (RMSE) in degrees. Bold marks the lowest reported value in each row for each metric. AISBridge uses rebuilt windows. AISFlow and TrajDiff values come from their original studies~\cite[Table~1]{aisflow} and~\cite[Table~3]{trajdiff}, respectively.}
\label{tab:benchmark}
\begin{tabular*}{0.88\linewidth}{@{\extracolsep{\fill}}ll rr rr rr@{}}
\toprule
 & & \multicolumn{2}{c}{AISBridge} & \multicolumn{2}{c}{AISFlow} & \multicolumn{2}{c}{TrajDiff} \\
\cmidrule(lr){3-4}\cmidrule(lr){5-6}\cmidrule(l){7-8}
Gap & Coordinate & MAE & RMSE & MAE & RMSE & MAE & RMSE \\
\midrule
6 h  & Latitude  & \textbf{0.0081} & \textbf{0.0149} & 0.0087 & 0.0171 & 0.0160 & 0.0230 \\
     & Longitude & \textbf{0.0143} & \textbf{0.0282} & 0.0157 & 0.0333 & 0.0270 & 0.0410 \\
\addlinespace
8 h  & Latitude  & \textbf{0.0112} & \textbf{0.0211} & 0.0120 & 0.0232 & 0.0200 & 0.0280 \\
     & Longitude & \textbf{0.0203} & \textbf{0.0416} & 0.0215 & 0.0438 & 0.0400 & 0.0560 \\
\addlinespace
10 h & Latitude  & \textbf{0.0150} & \textbf{0.0290} & 0.0165 & 0.0315 & 0.0260 & 0.0360 \\
     & Longitude & \textbf{0.0279} & \textbf{0.0570} & 0.0301 & 0.0615 & 0.0610 & 0.0890 \\
\bottomrule
\end{tabular*}
\end{minipage}\par

\par\addvspace{18pt}
\noindent\begin{minipage}{\linewidth}
  \centering
  \includegraphics[width=0.86\linewidth]{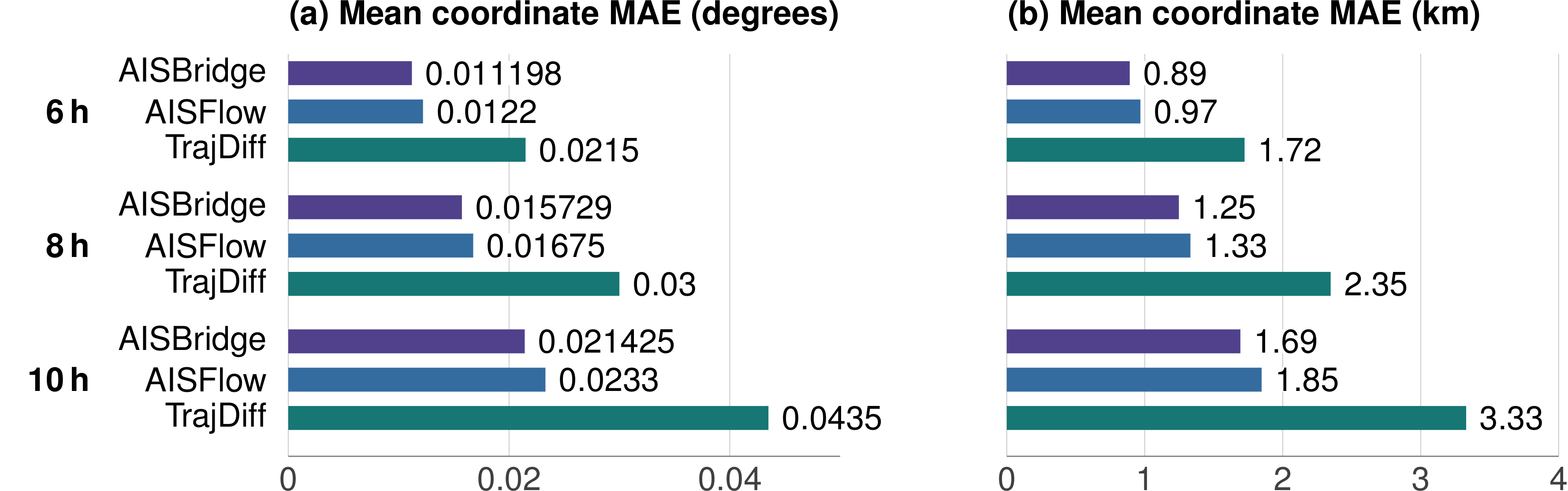}
  \captionof{figure}{Mean of latitude and longitude MAEs on each study's test windows. Panel (b) uses 111.195 and 61.777~km per degree at $56.25^\circ$N. The average of the two component errors differs from the distance in~\eqref{eq:distance}.}
  \label{fig:errorbars}
\end{minipage}

\par\addvspace{10pt}
Linear interpolation also had 6-7\% lower MAE on our windows than in the AISFlow study. Relative to interpolation within each study, AISBridge and AISFlow both reduced MAE by about 85\%, a difference of at most 0.36 percentage points (Table~\ref{tab:relative}). TrajDiff reduced MAE by 72-74\% in a smaller region sampled every ten minutes (Appendix~\ref{app:normalized}).

\par\addvspace{9pt}
\noindent\begin{minipage}{\linewidth}
  \centering
  \captionof{table}{Accuracy relative to linear interpolation on each study's own test set. The last two columns compare the remaining error ratios in~\eqref{eq:normalized}. Negative values favor AISBridge.}
  \label{tab:relative}
  \begin{tabular*}{0.92\linewidth}{@{\extracolsep{\fill}}l rrr rr@{}}
    \toprule
    & \multicolumn{3}{c}{MAE reduction (\%)} & \multicolumn{2}{c}{AISBridge vs.\ AISFlow (\%)}\\
    \cmidrule(lr){2-4}\cmidrule(l){5-6}
    Gap & AISBridge & AISFlow & TrajDiff & MAE ratio & RMSE ratio \\
    \midrule
    6 h & \textbf{85.19} & 84.84 & 73.13 & $-2.4$ & $-11.3$ \\
    8 h & 85.45 & \textbf{85.60} & 74.14 & $+1.0$ & $-3.1$ \\
    10 h & \textbf{85.28} & 84.99 & 71.84 & $-1.9$ & $-4.9$ \\
    \bottomrule
  \end{tabular*}
\end{minipage}
\par\addvspace{9pt}

AISBridge's normalized MAE was lower at 6 and 10~h and slightly higher at 8~h. Its normalized RMSE was lower at all three durations, though this result depends on how we handle position jumps (Section~\ref{sec:discussion}).

\subsection{What historical passages add on identical gaps}
On the same ten-hour gaps, linear interpolation missed the vessel by 18.81~km on average. Using both endpoint velocities in the free-motion bridge reduced this distance to 10.52~km. Adding historical passages brought it down to 2.65~km. Table~\ref{tab:paired} shows that adding the archive removed nearly three quarters of the motion model's error at each duration.

\par\addvspace{8pt}
\noindent\begin{minipage}{\linewidth}
  \centering
  \captionof{table}{Mean distance to the withheld vessel position on 15,430 identical gaps per duration. The last column gives the reduction relative to free motion with a 95\% vessel bootstrap interval.}
  \label{tab:paired}
  \begin{tabular*}{0.97\linewidth}{@{\extracolsep{\fill}}l rrr r@{}}
    \toprule
    & \multicolumn{3}{c}{Mean distance error (km)} & Reduction from adding\\
    \cmidrule(lr){2-4}
    Gap & Linear interpolation & Free motion & AISBridge & historical passages (\%)\\
    \midrule
    6 h  & 9.65  & 5.17  & \textbf{1.40} & 72.94 \quad [72.39, 73.49]\\
    8 h  & 13.92 & 7.76  & \textbf{1.96} & 74.77 \quad [74.22, 75.27]\\
    10 h & 18.81 & 10.52 & \textbf{2.65} & 74.76 \quad [74.21, 75.28]\\
    \bottomrule
  \end{tabular*}
\end{minipage}
\par\addvspace{7pt}

Figure~\ref{fig:gap} illustrates why the archive helps. The two reports constrain where the vessel enters and leaves the gap. The archived passages also indicate where it likely turns. In this example, that information reduces the mean distance error by almost 3~km.

\noindent\begin{minipage}{\linewidth}
  \centering
  \includegraphics[width=0.82\linewidth]{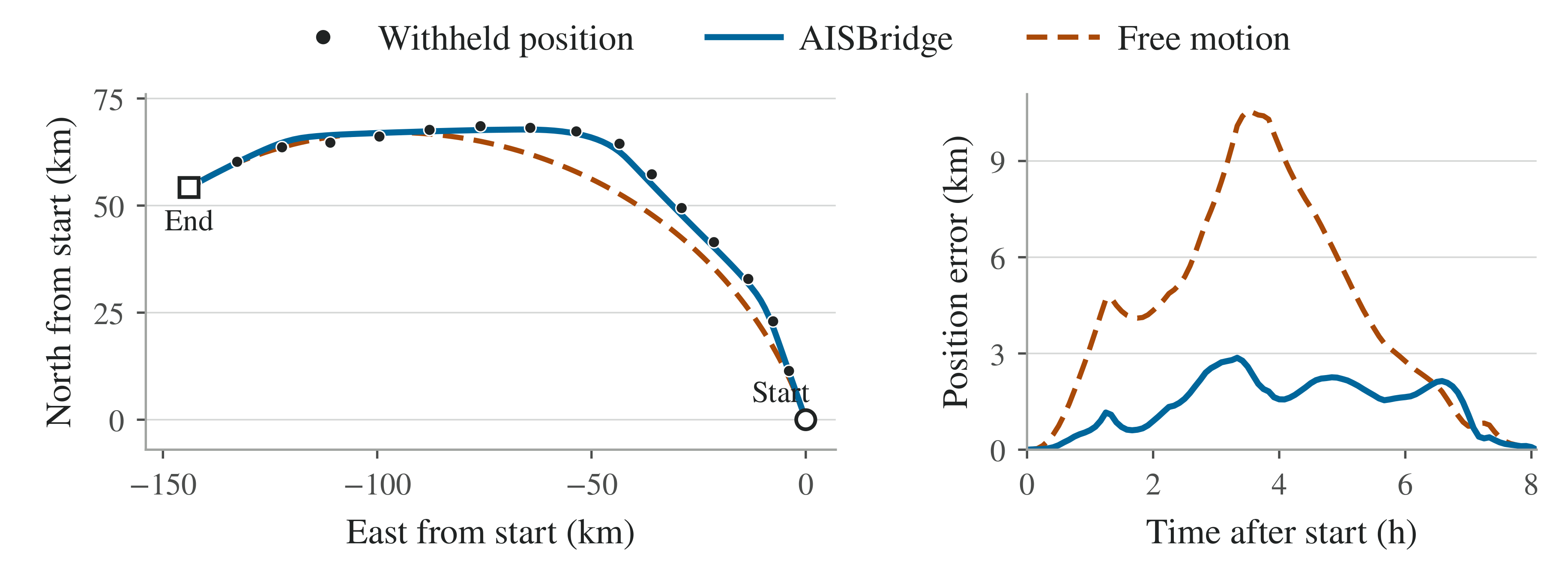}
  \captionof{figure}{Eight-hour gap at the median AISBridge error. Withheld positions appear every 30 minutes (left). Errors at five-minute intervals (right) average 1.37~km for AISBridge and 4.32~km for free motion.}
  \label{fig:gap}
\end{minipage}

\subsection{Identifying difficult gaps}
The posterior weight of free motion helped identify difficult gaps using only information available at reconstruction time. At 10~h, the archive received at least 99\% of the weight in 97.6\% of windows. Their mean distance error was 2.46~km. In the 240 windows where free motion received more than half the weight, the error rose to 12.64~km. Of these 240 gaps, 120 had a mean error above 10~km. Across the entire test set, 349 gaps exceeded that distance. Thus, a threshold of $w_0>0.5$ identified about one third of the large errors.

The nominal 95\% intervals in~\eqref{eq:interval} covered 94.9, 95.1 and 95.3\% of withheld coordinates at 6, 8 and 10~h. Mean interval widths grew from 4.65 to 6.81 and 9.98~km. Requiring both coordinates to remain inside their intervals throughout the gap reduced coverage to 67.4, 68.1 and 70.3\%. These empirical rates describe different events. Pointwise calibration places no requirement on coverage of the entire path. Positions within a voyage are dependent, and some calibration windows also served to compare settings.

\subsection{Computational cost}\label{sec:cost}
We index $N=\sum_j n_j=7{,}776{,}576$ archive positions once and form passages as needed for each gap.

\paragraph{Preparing the archive.}
For each stride $\omega$, we index eligible positions in a static two-dimensional $k$-d tree using SciPy's \texttt{cKDTree}~\cite{bentley1975,scipykdtree}. For fixed strides, building the trees takes $O(N\log N)$ operations and $O(N)$ space.

We compute the denominator in~\eqref{eq:prior} once per stride and gap length by counting passages of each duration. Track $j$ has $m_{j,\omega}=\lceil n_j/\omega\rceil$ eligible endpoints. For a separation of $\Delta$ stride intervals, it contributes $\max(m_{j,\omega}-\Delta,0)$ pairs. We multiply this count by $K(\Delta\omega\delta/T)$ and sum over tracks and separations allowed by~\eqref{eq:candidates}. This counts even distant passages without storing every pair.

\paragraph{Reconstructing one gap.}
We search each tree within radius $c b_\omega$ of each observed position. The searches can visit all $N$ samples in the worst case. Let $H$ count the matches across both endpoints and all strides. We sort matches by track and time. For each possible start, two binary searches locate the earliest and latest admissible ends on the same track. Sorting and finding these bounds take $O(H\log(1+H))$ operations.

If the bounds admit $C$ pairs, scoring them and normalizing their weights in~\eqref{eq:posterior} take $O(C)$ operations. Only the $J$ passages retained after pruning require evaluation at all $L$ missing times. Including the free-motion bridge, the mean and variance in~\eqref{eq:mean} and~\eqref{eq:spread} take $O((J+1)L)$ operations.

\paragraph{Effect of endpoint stride.}
At the largest radius (16~km), AISBridge allows every fourth sample to start or end a passage. On 9,000 validation gaps, we also tested an optimized search with stride~1 at all three radii. It evaluated each distinct passage once but still scored 6.31 times as many pairs as AISBridge (Appendix~\ref{app:strides}).

Using all historical endpoints at every spatial scale reduced mean distance error by only 0.38\%, even when redundant likelihood and trajectory calculations were eliminated. The proposed multistride implementation reduced CPU time by 72\% while retaining nearly the same reconstruction accuracy. After indexing, AISBridge used 112~ms of CPU time per gap compared with 399~ms for the optimized stride-1 search.

\paragraph{Adding a voyage without retraining.}
A new voyage can influence subsequent reconstructions once we make its endpoints searchable and update the prior probabilities. For example, a separate track of 144 samples adds 144, 72, and 36 entries at strides 1, 2, and 4. To use this track in the current implementation, we must rebuild the static trees and recompute the denominators in~\eqref{eq:prior}. Table~\ref{tab:updates} compares this approach with two alternatives for a growing archive.

\par\addvspace{6pt}
\noindent\begin{minipage}{\linewidth}
  \centering\small
  \captionof{table}{Cost of indexing a new track $j$ of $n_j$ samples in an archive of $N$ samples for a fixed set of strides. We used static trees in the experiments. The other two rows describe proposed alternatives.}
  \label{tab:updates}
  \begin{tabular*}{\linewidth}{@{\extracolsep{\fill}}lll@{}}
    \toprule
    Index strategy & Work to add the track & First use of the track\\
    \midrule
    Static $k$-d trees (current) & $O((N+n_j)\log(N+n_j))$ & After a full rebuild\\
    Dynamic balanced $k$-d trees (divided variant) & $O(n_j\log(N+n_j))$ & After inserting the endpoints\\
    Temporary buffer with periodic rebuilding & $O(n_j)$ to append & On the next buffer scan\\
    \bottomrule
  \end{tabular*}
\end{minipage}
\par\addvspace{6pt}

The divided $k$-d tree guarantees logarithmic insertion time per point even in the worst case~\cite{vankreveld1991}. The 144-sample track would require 252 point insertions across the three trees.

With a temporary buffer, we would scan recent tracks at each gap and combine the matches with those from the static trees~\cite[Appendix~I]{bentleysaxe1980}. For $B$ buffered samples, the scan adds $O(B)$ work per gap. Periodically rebuilding the trees over all $N+B$ samples costs $O((N+B)\log(N+B))$ and clears the buffer.

With either alternative, we can add the new track's weighted counts to each denominator. For fixed strides and gap lengths, this update costs the same regardless of archive size. Using one denominator per stride and gap length across the entire archive gives the same passage probabilities as a full rebuild.

\section{Discussion}\label{sec:discussion}
AISBridge and AISFlow each reduced the mean absolute error of linear interpolation by about 85\%. They obtain route information at different stages. AISFlow learns patterns of vessel motion during training~\cite{aisflow}. AISBridge retrieves examples of turns, speed changes, and waiting times when it reconstructs a gap. This lets us incorporate recent voyages by updating the archive, at the cost of a search for every gap (Section~\ref{sec:cost}).

\paragraph{Interpreting a reconstruction.}
For a ship passing an island, even the mean of two navigable routes can fall on land. AISBridge applies no coastline mask or vessel-specific speed bounds to the reconstructed path. An analyst checking a radar detection can inspect each candidate at the image time and its weight in~\eqref{eq:posterior}. A large free-motion weight indicates that the historical passages as a group offer little support for the two reports.

\paragraph{Sensitivity to data preparation.}
We chose the 0.5-knot threshold to exclude nearly stationary vessels and, in part, to bring interpolation errors closer to the published baseline. We introduced the 30-knot jump rule after inspecting an earlier test set. When we retained these jumps, mean coordinate MAE remained 3 to 6\% below the published AISFlow values, while mean coordinate RMSE rose to 6 to 18\% above them. Because RMSE gives large errors more weight, a few jumps can change the ordering of the methods.

\section{Conclusion}
AISBridge achieved accuracy comparable to the best published result in the AISFlow benchmark without training a neural network or using a GPU. Relative to linear interpolation, it achieved slightly lower MAE at six and ten hours and slightly higher MAE at eight hours. On identical test gaps, historical passages reduced the mean distance error of free motion alone by 73 to 75\%. The same probabilities that combine the paths tell an analyst which past voyages support a reconstruction and when the archive offers little guidance.

\section*{Data availability}
The Danish Maritime Authority provides the source AIS reports~\cite{dma}. Published errors come from~\cite[Table~1]{aisflow} and~\cite[Table~3]{trajdiff}.

\begingroup\small\raggedright\setlength{\bibsep}{0.9pt}
\bibliographystyle{unsrtnat}
\bibliography{references}
\endgroup

\clearpage
\appendix
\small

\section{Sensitivity to the composition of the archive}\label{app:archive}
We tested whether AISBridge benefits from later observations or the target vessel's own history. Under random splitting, the archive contained the same vessel for 15,252 of 15,430 test windows and the same track for 7,275.

We repartitioned all 77,149 windows with fixed settings (Table~\ref{tab:archive-splits}). The chronological archive ended on 9 January 2023 and testing began on 5 February. The other splits kept each track or each vessel in a single set.

\addvspace{8pt}
\noindent\begin{minipage}{\linewidth}
  \centering
  \captionof{table}{AISBridge error by archive split. Mean distances use the full test set of each split. Paired changes compare two archives on identical gaps, relative to the random-window archive. A positive change indicates higher error.}
  \label{tab:archive-splits}
  \begin{tabular}{@{}l r rrr r rrr@{}}
    \toprule
                     &              & \multicolumn{3}{c}{Mean distance (km)} &      & \multicolumn{3}{c}{Paired change (\%)}                                                                    \\
    \cmidrule(lr){3-5}\cmidrule(l){7-9}
    Split            & Test windows & 6 h                                    & 8 h  & 10 h                                   & Paired windows                        & 6 h    & 8 h    & 10 h   \\
    \midrule
    Random windows   & 15,430       & 1.40                                   & 1.96 & 2.65                                   & \multicolumn{4}{c}{Reference archive}                            \\
    Chronological    & 15,430       & 1.45                                   & 2.06 & 2.78                                   & 4,691                                 & $+1.3$ & $+0.8$ & $+1.2$ \\
    Held-out tracks  & 15,636       & 1.43                                   & 1.99 & 2.68                                   & 4,599                                 & $+1.3$ & $+0.1$ & $-0.6$ \\
    Held-out vessels & 15,921       & 1.49                                   & 2.13 & 2.90                                   & 4,825                                 & $+4.4$ & $+5.4$ & $+6.6$ \\
    \bottomrule
  \end{tabular}
\end{minipage}
\par\addvspace{8pt}

For each alternative split, we selected test windows absent from the random-window archive. We then reconstructed the same hidden positions twice, once with each archive. At 10~h the estimated increase for the chronological split was 1.2\% (95\% vessel-bootstrap interval, $-0.1$ to $+2.6$\%). Excluding the target vessel raised error by 6.6\% (2.7 to 11.4\%). Each change uses its own paired subset. These are retrospective checks. The chronological, track and vessel test sets contain 630, 583 and 595 of the 3,000 original validation windows used to compare configurations. The motion parameters also come from a later period.

Across the full test sets, the MAE ratios at 6, 8 and 10~h were 0.1545, 0.1538 and 0.1559 for the chronological split, 0.1536, 0.1494 and 0.1499 for held-out tracks, and 0.1593, 0.1587 and 0.1596 for held-out vessels.

\section{Errors relative to linear interpolation}\label{app:normalized}
Table~\ref{tab:normalized} gives the inputs to~\eqref{eq:normalized}. We compute the percentage reduction as $100(1-R_{\mathrm{MAE}})$ and differences between methods as $100(R_E^{\mathrm{AISBridge}}/R_E^{\mathrm{AISFlow}}-1)$ before rounding. The 95\% vessel bootstrap intervals for the AISBridge MAE reductions were 84.85 to 85.51\%, 85.11 to 85.80\% and 84.91 to 85.64\%, respectively.

\addvspace{6pt}
\noindent\begin{minipage}{\linewidth}
  \centering
  \captionof{table}{Errors relative to linear interpolation (LI). Model and LI errors are in degrees. Bold marks the lowest MAE and RMSE ratios and the largest MAE reduction at each gap length. Each study uses its own test windows.}
  \label{tab:normalized}
  \renewcommand{\arraystretch}{1.10}
  \setlength{\tabcolsep}{4pt}
  \begin{tabular*}{\linewidth}{@{\extracolsep{\fill}}l l rrr rrr r@{}}
    \toprule
    & & \multicolumn{3}{c}{Mean coordinate MAE} & \multicolumn{3}{c}{Mean coordinate RMSE} & MAE reduction\\
    \cmidrule(lr){3-5}\cmidrule(lr){6-8}\cmidrule(l){9-9}
    Gap & Method & Model & LI & Ratio & Model & LI & Ratio & vs.\ LI\\
    \midrule
    6 h & AISBridge & 0.011198 & 0.075626 & \textbf{0.1481} & 0.021560 & 0.113166 & \textbf{0.1905} & \textbf{85.19\%}\\
    & AISFlow   & 0.012200 & 0.080450 & 0.1516 & 0.025200 & 0.117300 & 0.2148 & 84.84\%\\
    & TrajDiff  & 0.021500 & 0.080000 & 0.2688 & 0.032000 & 0.117000 & 0.2735 & 73.13\%\\
    \addlinespace
    8 h & AISBridge & 0.015729 & 0.108096 & 0.1455 & 0.031329 & 0.159888 & \textbf{0.1959} & 85.45\%\\
    & AISFlow   & 0.016750 & 0.116300 & \textbf{0.1440} & 0.033500 & 0.165600 & 0.2023 & \textbf{85.60\%}\\
    & TrajDiff  & 0.030000 & 0.116000 & 0.2586 & 0.042000 & 0.165000 & 0.2545 & 74.14\%\\
    \addlinespace
    10 h & AISBridge & 0.021425 & 0.145527 & \textbf{0.1472} & 0.043016 & 0.212777 & \textbf{0.2022} & \textbf{85.28\%}\\
    & AISFlow   & 0.023300 & 0.155250 & 0.1501 & 0.046500 & 0.218650 & 0.2127 & 84.99\%\\
    & TrajDiff  & 0.043500 & 0.154500 & 0.2816 & 0.062500 & 0.218000 & 0.2867 & 71.84\%\\
    \bottomrule
  \end{tabular*}
\end{minipage}
\par\addvspace{6pt}

We use LI from~\cite[Table~1]{aisflow} for AISFlow and~\cite[Table~3]{trajdiff} for TrajDiff. The published TrajDiff errors agree across papers, but the LI values differ. TrajDiff used ten-minute samples in a smaller region ($54.0$ to $57.9^\circ$N, $9.9$ to $13.7^\circ$E). Sampling, region, preprocessing and mask selection can still affect the ratios.

\clearpage
\section{Endpoint stride and computational cost}\label{app:strides}
A wider search finds more possible starts and more possible ends. Each start can match several ends on the same voyage. We measured the cost of scoring these pairs at three fixed spatial scales, then varied the stride, position spread and search radius independently.

\subsection{Three search strategies at fixed spatial scales}\label{app:stride-searches}
We used the 54,004 archive windows and the 3,000 validation windows from Section~\ref{sec:settings}. These validation windows cover 1,981 vessels. We masked 6, 8 and 10~h separately in each window and gave all three implementations the same 9,000 gaps. We computed MDE by~\eqref{eq:distance} at each duration and gave the three durations equal weight.

\paragraph{Eligible endpoints.}
Let $k\in\{1,2,4\}$ index the spatial scales. At scale $k$, the position spread is $b_k=k$~km and the radius is $4b_k$. We keep the scale probabilities $(\pi_1,\pi_2,\pi_4)=(0.60,0.25,0.15)$ fixed as we vary the stride $\omega$. Stride determines which samples can start or end a passage. All three implementations retain every intermediate sample.

\begin{itemize}
  \item \textbf{Multistride (AISBridge).} We set $\omega=k$ and query one $k$-d tree per scale at each observed position. At radii of 4, 8 and 16~km, eligible endpoints are 5, 10 and 20 minutes apart, respectively.
  \item \textbf{Stride 1, separate searches.} We query the same tree of all samples at each of the three radii. A passage that matches at all three scales receives three scores and can contribute three times to the path sum.
  \item \textbf{Stride 1, combined search.} We query that tree once per observed position at 16~km. For each admissible pair, we combine the spatial likelihoods before evaluating the velocity likelihood and the path once.
\end{itemize}

\paragraph{Combining the scores.}
With stride~1 throughout, a passage $\ell=(j,1,k_a,k_b)$ has the same duration, velocity residuals and corrected path at every scale. Only the scale probability and the two position densities vary. Let $F_\ell$ denote the joint density of the two position offsets after averaging over the scale. The combined passage score $B_\ell^{\mathrm{comb}}$ follows by summing~\eqref{eq:histweight} over scales,
\begin{equation}
  F_\ell=\sum_{k\in\{1,2,4\}}\pi_k f_k(\xi_{\ell a})f_k(\xi_{\ell b}),\qquad
  B_\ell^{\mathrm{comb}}=(1-\varepsilon)
  \frac{K(\rho_\ell)}{\sum_{q\in\mathcal A_1(T)}K(\rho_q)}
  F_\ell\prod_{i\in\{a,b\}}g_{\ell i}(d_{\ell i}).
  \label{eq:combined-stride}
\end{equation}
Both ends must match at the \emph{same} scale. For example, offsets of 3 and 6~km qualify at radii of 8 and 16~km. The 4~km term vanishes by~\eqref{eq:density}. The combined search sums the two remaining terms in $F_\ell$ and evaluates the path in~\eqref{eq:histpath} once. We include the free-motion score $B_0$ once when normalizing the scores in~\eqref{eq:posterior}.

\par\addvspace{5pt}
\noindent\begin{minipage}{\linewidth}
  \centering
  \captionof{table}{Validation accuracy and mean cost per gap. Before pruning, a pair counts once per matching scale in the first two rows and once across all scales in the last row. The last column gives CPU time relative to AISBridge.}
  \label{tab:stride-cost}
  \setlength{\tabcolsep}{3pt}
  \begin{tabular*}{\linewidth}{@{\extracolsep{\fill}}l rrrr r rr@{}}
    \toprule
    & \multicolumn{4}{c}{Mean distance error (km)} & Pair & \multicolumn{2}{c}{CPU time}\\
    \cmidrule(lr){2-5}\cmidrule(l){7-8}
    Search & 6 h & 8 h & 10 h & Mean & evaluations & ms & Relative\\
    \midrule
    Multistride & 1.4136 & 1.9982 & 2.6504 & 2.0208 & 90,518 & 112.46 & $1.00\times$\\
    Stride 1, separate & 1.4108 & 1.9899 & 2.6386 & 2.0131 & 715,023 & 567.00 & $5.04\times$\\
    Stride 1, combined & 1.4108 & 1.9899 & 2.6386 & 2.0131 & 571,049 & 398.91 & $3.55\times$\\
    \bottomrule
  \end{tabular*}
\end{minipage}
\par\addvspace{5pt}

\paragraph{Accuracy.}
The two stride-1 searches give the same posterior mean before pruning. Pruning applies to individual scores, so combining scores can change which terms survive. Across 864,000 positions the largest difference was 0.139~mm. Without pruning, the two searches agreed to within 5~nm on six checks, two per duration.

Relative to AISBridge, the combined search reduced MDE by 2.76, 8.31 and 11.83~m at 6, 8 and 10~h (Table~\ref{tab:stride-cost}). The mean reduction was 7.63~m (0.38\%). Its paired 95\% interval was 2.72 to 12.69~m. We drew 5,000 bootstrap samples of validation vessels with replacement, keeping each vessel's windows and masks together. We took the 2.5th and 97.5th percentiles of the differences in mean error.

\paragraph{CPU time.}
We timed reconstruction on an AMD EPYC 9965 system after loading the data, building the trees and warming up all three implementations. We distributed batches of six gaps across 48 workers. Each worker ran all three methods on each assigned batch in randomized order. For each method, we divided the total process CPU time for computing positions and variances by 9,000. Error evaluation was outside the timed interval.

Combining the stride-1 searches removed 20.1\% of pair evaluations and saved 29.6\% of CPU time. The combined search still scored 6.31 times as many pairs as AISBridge. Restricting eligible endpoints at the two wider radii reduced CPU time from 398.91 to 112.46~ms per gap, a saving of 71.8\%.

\clearpage
\subsection{Separating endpoint stride, position spread and search radius}\label{app:stride-factors}
The single-scale comparison in Section~\ref{sec:settings} changed three quantities together. Stride controls the eligible endpoints. The radius determines which of them enter the search. The position spread determines the penalty for a given offset within that radius. We varied these three choices independently on the same 3,000 validation windows at 6 and 10~h, the two durations used to compare model settings.

\paragraph{Controlled comparisons.}
Table~\ref{tab:stride-factors} reports all eight combinations. A single value in a column applies to every scale. When a column lists three values, they correspond to the scale probabilities $0.60,0.25,0.15$ in that order. When all three settings are constant, the identical components reduce to one. For each scale we recomputed the duration normalization in~\eqref{eq:prior} on its eligible grid. We set $c$ in~\eqref{eq:density} to the radius divided by the spread at that scale, so the truncated density integrates to one. All other model settings remained fixed.

\par\addvspace{6pt}
\noindent\begin{minipage}{\linewidth}
  \centering
  \captionof{table}{Separate searches on 6,000 validation gaps. The mean gives equal weight to the two durations. The first row uses only the finest scale. The last two rows hold the spatial model fixed and change the endpoint stride.}
  \label{tab:stride-factors}
  \renewcommand{\arraystretch}{1.10}
  \begin{tabular*}{\linewidth}{@{\extracolsep{\fill}}l l l rrr r@{}}
    \toprule
    & Position spread & Search radius & \multicolumn{3}{c}{Mean distance error (km)} & CPU time\\
    \cmidrule(lr){4-6}
    Stride & (km) & (km) & 6 h & 10 h & Mean & (ms/gap)\\
    \midrule
    1       & 1       & 4        & 1.4150 & 2.7342 & 2.0746 & 32\\
    1, 2, 4 & 1       & 4        & 1.4166 & 2.7348 & 2.0757 & 46\\
    \addlinespace
    1       & 1       & 4, 8, 16 & 1.4151 & 2.7262 & 2.0706 & 190\\
    1, 2, 4 & 1       & 4, 8, 16 & 1.4173 & 2.7299 & 2.0736 & 73\\
    \addlinespace
    1       & 1, 2, 4 & 4        & 1.4146 & 2.7198 & 2.0672 & 95\\
    1, 2, 4 & 1, 2, 4 & 4        & 1.4158 & 2.7261 & 2.0710 & 47\\
    \addlinespace
    1       & 1, 2, 4 & 4, 8, 16 & 1.4108 & 2.6386 & 2.0247 & 635\\
    1, 2, 4 & 1, 2, 4 & 4, 8, 16 & 1.4136 & 2.6504 & 2.0320 & 104\\
    \bottomrule
  \end{tabular*}
\end{minipage}
\par\addvspace{6pt}

\paragraph{Effect of spatial matching.}
At stride~1, increasing the radius alone reduced MDE by 4.0~m. Increasing the spread alone saved 7.4~m. Increasing both reduced MDE by 49.9~m. The gain was 4.2~m at 6~h and 95.6~m at 10~h.

An endpoint 8~km away illustrates this interaction. Relative to an exact match at the same scale, its position density in~\eqref{eq:density} is $\exp[-8^2/(2b_k^2)]$ when $b_k$ is in kilometers and the radius reaches 8~km. At spreads of 1, 2 and 4~km, the ratios are $1.27\times10^{-14}$, $0.000335$ and $0.135$, respectively. A wider radius admits the endpoint, but it carries little weight if the spread remains 1~km.

\paragraph{Effect of stride.}
At the finest spatial scale, introducing coarser strides changed MDE by $+1.1$~m. With all three spatial scales, coarser strides increased MDE by 7.3~m and reduced the mean pair count from 718,094 to 91,232. The timings in Table~\ref{tab:stride-factors} come from a separate two-duration run. Table~\ref{tab:stride-cost} compares the optimized search and AISBridge within a single three-duration run.

\paragraph{Check on the remaining validation windows.}
We evaluated the three configurations in Table~\ref{tab:stride-check} on the 4,715 windows excluded from model selection. These windows cover 2,613 vessels, of which 1,139 also occur in the 3,000-window sample. We masked all three durations in each window and used the paired bootstrap procedure from Appendix~\ref{app:stride-searches}.

\par\addvspace{6pt}
\noindent\begin{minipage}{\linewidth}
  \centering
  \captionof{table}{Mean distance error (km) on the remaining 14,145 validation gaps. The last two rows use identical spatial scales.}
  \label{tab:stride-check}
  \begin{tabular*}{\linewidth}{@{\extracolsep{\fill}}l rrr r@{}}
    \toprule
    Search & 6 h & 8 h & 10 h & Mean\\
    \midrule
    Finest scale only & 1.4526 & 2.0826 & 2.8220 & 2.1191\\
    Multistride (AISBridge) & 1.4287 & 2.0434 & 2.7428 & 2.0716\\
    Stride 1, separate searches & 1.4253 & 2.0417 & 2.7352 & 2.0674\\
    \bottomrule
  \end{tabular*}
\end{minipage}
\par\addvspace{6pt}

Across these windows, AISBridge reduced MDE by 47.45~m relative to the finest scale alone (95\% interval 33.45 to 62.28~m). Using stride~1 at all three scales reduced MDE by a further 4.26~m (95\% interval $-2.68$ to $11.44$~m). The advantage of wider spatial matching persisted, while the smaller gain from admitting every endpoint remained uncertain.

\end{document}